\documentclass[reqno]{amsart}

\usepackage{amsmath}
\usepackage{amsfonts}
\usepackage{rotating}
\usepackage{bbm}
\usepackage[all,cmtip]{xy}
\usepackage{amscd}
 
\usepackage{tikz-cd}              
\usepackage{tikz}
 \usepackage{pgfplots}

\usepackage{graphicx}
\usepackage{subcaption}
 \usetikzlibrary{arrows}
 \tikzset{>=latex}
\usetikzlibrary{arrows.meta}
\pgfplotsset{compat=1.10}
\usetikzlibrary{decorations.markings}

\usepgfplotslibrary{fillbetween}
\usetikzlibrary{patterns}
\usepackage{mathrsfs}
\usepackage{color}
\usepackage{xcolor}
\usepackage{mathtools}
\usepackage{amssymb}
\usepackage[latin1]{inputenc}
\usepackage{graphicx}
\usepackage{dsfont}
 \usepackage{hyperref}
\usepackage{enumerate}
\usepackage{marginnote}

\usepackage{subcaption}
 \usepackage{comment}

\newtheorem{theorem}{Theorem}[section]

\newtheorem{lemma}[theorem]{Lemma}
\newtheorem{proposition}[theorem]{Proposition}

\theoremstyle{definition}

\theoremstyle{remark}
\newtheorem{remark}[theorem]{Remark}

\newcommand{\C}{{\mathbb{C}}}

\newcommand{\R}{{\mathbb{R}}}

\newcommand{\Z}{{\mathbb{Z}}}

\renewcommand{\epsilon}{\varepsilon}
\renewcommand{\theta}{\vartheta}

\begin{document}

\title[Symmetric ratios greater than one]{Symmetric   ratios greater than one for strictly convex hypersurfaces and pinched two-spheres}

\author[S. Kim]{Seongchan Kim}
   \address{Department of Mathematics Education, Kongju National University, Gongju 32588, Republic of Korea}
   \email {seongchankim@kongju.ac.kr}
%


\setcounter{tocdepth}{3}

 \begin{abstract}
   In this note, we exhibit examples with symmetric ratios greater than one in two settings.  First, we observe that  the examples    in \cite[Section 2.4]{KKK}   can in fact be chosen  strictly convex. This provides a negative answer to the question raised in \cite[Section 1]{KKK}, asking whether every symmetric convex domain with smooth boundary  has symmetric ratio equal to one. We then give a geodesic analogue: for every $\delta \in (0,1),$ we construct a $\delta$-pinched Riemannian two-sphere with geodesic symmetric ratio greater than one.  We also observe an upper bound in terms of curvature pinching for the symmetric ratio of metrics of revolution invariant under reflection with respect to the equator. However, positive Gaussian curvature alone does not yield a uniform upper bound.

  \end{abstract}
   \maketitle

   


\section{Introduction}

Let $\Sigma \subset \R^{2n}$ be a smooth  compact star-shaped hypersurface   and let $\rho \colon \R^{2n}\to \R^{2n}$ be an anti-symplectic involution, i.e.~$\rho^2 ={\rm Id}$ and $\rho^* d\lambda_0 = - d \lambda_0.$   Here, 
\[
\lambda_0 = \frac{1}{2} \sum_{j=1}^n (  x_j dy_j - y_j dx_j)
\]
is the standard Liouville form on $\R^{2n} \equiv \C^n.$   If $\Sigma$ is invariant under $\rho,$ then we call $\Sigma$ symmetric.   We always assume that  ${\rm Fix}(\rho) \cap \Sigma \neq \emptyset.$ 

A closed characteristic  of $\Sigma$ is a closed leaf of  the characteristic line bundle $\mathcal{L}_\Sigma = \ker ( d\lambda_0 |_{\Sigma} ).$  It is called symmetric if its image is invariant under $\rho.$ As explained in \cite[Lemma 4.7]{KKK},   the one-form $\lambda:= \frac{1}{2}(\lambda_0 - \rho^* \lambda_0)$ satisfies $d\lambda = d\lambda_0$ and $\rho^*\lambda = - \lambda.$ Its Liouville vector field $X_\lambda,$ defined by $d\lambda_0 (X_\lambda, \cdot) = \lambda,$ is positively transverse to $\Sigma,$ so that  the restriction $\alpha:=\lambda|_{\Sigma}$ is a contact form, and its  Reeb vector field  $R = R_\alpha$  spans $\mathcal{L}_\Sigma.$ As a result, every closed characteristic admits a parametrization by $R.$   We will refer to   a Reeb parametrization of a closed characteristic as a periodic orbit. 
If $\gamma_x \colon \R / T \Z \to \Sigma$ is a simply covered periodic Reeb orbit corresponding to  a closed characteristic $x$, we define its period (or action) by   $\mathcal{A}(x):=\int_{\gamma_x} \alpha.$ Equivalently, we have $\mathcal{A}(x)=T.$ Then the systole of $\Sigma$ is defined as
\[
\ell_{\min}(\Sigma):= \inf \{ T>0 \mid \text{$\exists$ a periodic orbit of period $T$}\}.
\]
Since $\rho_*R = -R, $ if a closed characteristic $x$ is symmetric, i.e.~if its image is   invariant under $\rho,$ then it has  a Reeb parametrization $\gamma$   such that $\rho(\gamma(t)) = \gamma(-t),\;\forall t.$ We call such a parametrization a symmetric periodic orbit. Define the symmetric systole~by
\begin{align*}
 \ell_{\min}^{\rm sym}(\Sigma ,\rho):=  \inf \{ T>0 \mid \text{$\exists$ a symmetric periodic orbit of period $T$}\}.
 \end{align*}
The symmetric ratio of the symmetric hypersurface $(\Sigma, \rho)$ is then defined by   
\[
\mathfrak{R}(\Sigma,   \rho):= \frac{\ell_{\min}^{\rm sym}(\Sigma,  \rho)}{\ell_{\min}(\Sigma ) } \in [1,\infty].
\]
The involution $\rho$ permutes the closed characteristics and preserves their action. Indeed, if $\gamma$ is  a Reeb orbit of period $T,$ then $\gamma_\rho(t):=\rho(\gamma(-t))$ is again a Reeb orbit of the same period. Consequently, if $\mathfrak{R}(\Sigma, \rho)>1,$ then each closed characteristic of minimal action is paired with a geometrically distinct closed characteristic of the same action. In particular, there are at least two geometrically distinct closed characteristics of minimal action. Conversely, if the closed characteristic of minimal action is geometrically unique, then it is symmetric and $\mathfrak{R}(\Sigma,\rho)=1.$

In \cite{KKK}, the authors proved  $1\leq \mathfrak{R}(\Sigma, \rho) \leq 2$  for symmetric  convex domains with smooth boundary   and   asked  whether $\mathfrak{R}(\Sigma,   \rho)=1$ always holds. Their examples include cases with symmetric ratio equal to one,  e.g.~smooth star-shaped toric domains, as well as  star-shaped   or restricted contact type hypersurfaces for which the symmetric ratio is greater than one or even arbitrarily large.



We first revisit   the symmetric star-shaped hypersurfaces with symmetric ratio slightly greater than one, constructed in \cite[Section 2.4]{KKK}, and observe that they can be chosen strictly convex. Thus   even in the strictly convex case, the shortest periodic orbit need not be symmetric. The details are reviewed in Section \ref{sec:convex}.
This should be contrasted with the centrally symmetric case. Recall that a hypersurface is called centrally symmetric if it is invariant under the antipodal map. Likewise, a closed characteristic is called centrally symmetric if its image is invariant under the antipodal map. It was proved in \cite[Corollary 2.2]{AKKa17} that every closed characteristic of minimal action on a smooth strictly convex centrally symmetric    hypersurface is itself centrally symmetric. The antipodal map is a  symplectic involution, whereas the involutions considered in \cite{KKK}  are anti-symplectic. Our observation shows that the analogous statement fails for  anti-symplectic involutions.

We also give a geodesic analogue.  Let $(S^2, g)$ be a Riemannian two-sphere equipped with an isometric involution   $\iota \colon S^2 \to S^2,$ i.e.~a smooth involution satisfying  $\iota^*g =g.$ A closed geodesic $\gamma$  is called symmetric if, up to time-shift, $\iota(\gamma(t)) = \gamma(-t)$ for all $t.$ Note that this is a condition on a parametrization, not merely invariance of the image under $\iota.$

\begin{remark}\label{rmk:intrp}
The above definition agrees with symmetry of Reeb  orbits. The unit-speed geodesic flow is the Reeb flow of the Liouville contact form $ \alpha_g$ on the unit tangent bundle $U_g S^2,$ 
where $\alpha_g$ denotes the standard Liouville form   with respect to $g,$ given by $(\alpha_g)_{(q,v)}(\xi)=g_q(v,d\pi(\xi)).$ Here $\pi \colon U_g S^2 \to S^2$ denotes the bundle projection.
The involution
\[
\rho_\iota(q,v)=(  \iota(q), -d\iota(q)v)
\]
satisfies $\rho_\iota^*\alpha_g = -\alpha_g .$ Hence, a unit-speed closed geodesic is symmetric if and only if its unit tangent lift is a symmetric closed Reeb orbit, and its length equals the Reeb action. For example, if $\iota\colon S^2 \to S^2,$ $(x,y,z)\mapsto (x,y,-z)$ is the reflection with respect to the equator $Q = \{z=0\},$ then the fixed point set of $\rho_\iota$ is the unit normal bundle 
\[
{\rm Fix}(\rho_\iota) = \{ (q,v) \in U_g S^2 \mid q\in Q, \; v \perp_g T_q Q\}.
\]
By uniqueness, a closed geodesic is symmetric if and only if it meets $Q$ orthogonally. Since $Q$ is the fixed point set of the isometry $\iota,$ it is a closed geodesic. The involution $\rho_\iota$ exchanges the two oriented lifts of $Q,$ so neither is symmetric. 
\end{remark}

We define the geodesic systole by
\[
\ell_{\min}(S^2, g) := \inf \{ \ell_g (\gamma) \mid \text{$\gamma$ is a non-constant closed geodesic}\}
\]
and the symmetric geodesic systole by
\[
\ell_{\min}^{\rm sym}(S^2, g,\iota) := \inf \{ \ell_g (\gamma) \mid \text{$\gamma$ is a non-constant symmetric closed geodesic}\},
\]
where $\ell_g$ indicates the length with respect to the metric $g.$ Then the (geodesic) symmetric ratio is defined by
\[
\mathfrak{R}(S^2, g, \iota) = \frac{\ell_{\min}^{\rm sym}(S^2, g,\iota) }{\ell_{\min}(S^2, g) } \in [1, \infty].
\]
The following statement   shows that the symmetric ratio may be greater than one  even under an arbitrarily strong pinching condition.

 \begin{theorem}\label{thm:main} Consider the reflection $\iota \colon S^2 \to S^2, \; (x,y,z)\mapsto (x,y,-z).$  
     For every $\delta \in (0,1),$ there exists a smooth $\iota$-invariant Riemannian metric $g$ on $S^2$ such that $\delta < K_g \leq 1,$ where $K_g$ denotes the Gaussian curvature of $g,$  and   
     \[
     \mathfrak{R}(S^2, g, \iota)>1 + \frac{1-\delta}{8}.
     \]

 \end{theorem}

 For metrics of revolution about the $z$-axis invariant under the reflection  $\iota$ as in Theorem \ref{thm:main},  the curvature bounds $\delta \leq K_g \leq 1$ with $\delta \in (0,1]$ imply 
 \[
 1 \leq \mathfrak{R}(S^2,g,\iota) \leq \delta^{-1/2}.
 \]
Thus, the symmetric ratio tends to one as $\delta \to 1.$
However,  positive Gaussian curvature alone gives no uniform upper bound. 
 These observations are discussed in Section \ref{sec:last}.


\subsection*{Acknowledgments} The author acknowledges   support  by the National Research Foundation of Korea (NRF) grant funded by the Korea government (MSIT) (No.\ RS-2025-16070003) and the research grant of Kongju National University in 2026 (Grant number: 2026-0699-01).  
The author thanks the anonymous referee for valuable comments and suggestions, which   simplified the proofs and improved the presentation.

\subsection*{AI disclosure}    AI tools assisted with  generating figures, language refinement, simplifying parts of the proofs, and  clarifying the expositions. The author  has verified the computations and takes full responsibility for the content of this paper.


\section{Convex hypersurfaces with symmetric ratio greater than one}\label{sec:convex}

The symmetric star-shaped hypersurfaces with $\mathfrak{R}>1$ constructed in \cite[Section 2.4]{KKK} can   be chosen strictly convex, so this already answers negatively the question whether every symmetric   convex hypersurface satisfies $\mathfrak{R}=1.$

\begin{proposition}
    For every $n \geq 2,$ there is a symmetric strictly convex hypersurface in $\R^{2n}$ with symmetric ratio greater than one. The symmetric ratio can be chosen arbitrarily close to one.
\end{proposition}
\begin{proof}
Let $\rho \colon \C^n \to \C^n$ be complex conjugation. The construction in  \cite[Section 2.4]{KKK} gives a smooth $\rho$-invariant function $ f \colon S^{2n-1} \to [0, \infty)$ such that, for all sufficiently small $\varepsilon>0, $ the symmetric star-shaped domain $K_\varepsilon$ bounded by $\Sigma_\varepsilon = \{ \sqrt{1+\varepsilon f(z)}z \mid z \in S^{2n-1}\}$ satisfies $\mathfrak{R}(\Sigma_{\varepsilon}, \rho) >1$ and $\mathfrak{R}(\Sigma_\varepsilon,\rho)\to 1$ as $\varepsilon \to 0.$  Moreover, $\Sigma_\varepsilon \to S^{2n-1}$ in $C^2.$ Since every sufficiently   $C^2$-small perturbation of the round sphere bounds a strictly convex domain, $K_\varepsilon$ is  strictly convex  for all sufficiently small  $\varepsilon>0,$  completing the proof.
\end{proof}

\section{Pinched two-spheres with symmetric ratio greater  than one}\label{sec:pinching}

In this section we prove Theorem \ref{thm:main} directly using the rotational symmetry of the metric.   
 Let $g_0$ be the   round metric on the unit sphere $S^2 \subset \R^3.$ 
 Consider the reflection with respect to the equator $Q = \{ z=0\}$
\[
\iota \colon S^2 \to S^2, \quad (x,y,z) \mapsto (x,y,-z).
\]
Note that $ Q={\rm Fix}(\iota)$ and that $\iota$ is orientation-reversing. Given $\varepsilon>0,$ define
\[
g_\varepsilon:=e^{2\varepsilon z^2}g_0.
\]
Note that $\iota$ is an isometry of $(S^2, g_\varepsilon).$ This metric is chosen so that the equator remains a geodesic and keeps its $g_0$-length.

\begin{lemma}\label{eq:Qstaillofepsilon}
    For each $\varepsilon>0,$ the equator $Q$ is a $g_\varepsilon$-geodesic with length $\ell_{g_{\varepsilon}}(Q)  = \ell_{g_0}(Q)=2 \pi.$ Moreover, it is not symmetric with respect to $\iota.$ See Remark \ref{rmk:intrp}.
\end{lemma}
\begin{proof}
Let $\gamma= \gamma_{q,v}$ be the $g_\varepsilon$-geodesic with initial conditions   $\gamma(0)=q \in Q$ and $\dot{\gamma}(0)=v \in T_q Q \setminus \{  0 \}.$ Since $\iota$ is a $g_\varepsilon$-isometry, the composition $\iota \circ \gamma$ is also a $g_\varepsilon$-geodesic. Moreover, it has the same initial conditions as $\gamma.$
By uniqueness of geodesics, this shows that $\iota(\gamma(t))=\gamma(t)$ for all $t.$ In other words, $\gamma(t) \in Q $ for all $t.$ Moreover, $g_\varepsilon |_Q = g_0|_Q $ implies   $\ell_{g_\varepsilon}(Q)=2\pi.$     Assume by contradiction that $Q$ is symmetric, so that it admits a   non-constant geodesic parametrization $\gamma$ such that   $\iota(\gamma(t))=\gamma(-t).$ Since  $\iota|_{Q} = {\rm Id},$ we have $\gamma(t)=\gamma(-t),  \forall t ,$ and hence   $\dot{\gamma}(0)=0,$ a contradiction.
This finishes the proof.
\end{proof}

   Since both $g_0$ and $z^2$ are invariant under rotations about the $z$-axis and reflections about planes containing the $z$-axis, so is the metric $g_\varepsilon.$ Recall that a meridian is a great circle through the poles $(0,0,\pm1).$

\begin{lemma}\label{lem:syj}
    The symmetric closed geodesics of $(S^2, g_\varepsilon, \iota)$ are exactly the meridians and their iterates.
\end{lemma}
\begin{proof}
Let $\gamma$ be a symmetric closed geodesic, parametrized so that  $\iota(\gamma(t))=\gamma(-t).$ Then $\gamma(0)\in {\rm Fix}(\iota)=Q.$ Differentiating the symmetry relation at $t=0$ gives  $d\iota( \dot{\gamma}(0))=- \dot{\gamma}(0).$ This shows that $\dot{\gamma}(0)$ is orthogonal to $Q.$  Let $\sigma$ be the reflection with respect to the plane containing the $z$-axis and $\gamma(0).$ Note that it is an isometry.  Since $\dot{\gamma}(0)$ is parallel to the $z$-axis, we then have $\sigma(\gamma(0))=\gamma(0)$ and $d \sigma ( \dot{\gamma}(0) ) = \dot{\gamma}(0).$ Arguing as in Lemma \ref{eq:Qstaillofepsilon}, uniqueness now gives $\sigma \circ \gamma=\gamma.$ Therefore, $\gamma$ is contained in ${\rm Fix}(\sigma),$ which is a meridian.
Conversely,  each meridian is a closed geodesic. Indeed, reflection with respect to the plane containing a meridian is an isometry acting as the identity on that meridian. The uniqueness argument, as before, shows that the meridian is a geodesic, up to reparametrization. Let $\gamma$ be a geodesic parametrization of a meridian with $\gamma(0)\in Q.$ Since $d\iota(\gamma(0))\dot{\gamma}(0)=-\dot{\gamma}(0),$ the geodesics $\gamma(t)$ and $\iota(\gamma(-t))$ have the same initial data and hence coincide.  This completes the proof.
\end{proof}

\noindent
{\it Proof of Theorem \ref{thm:main}.} Since rotations about the $z$-axis are $g_\varepsilon$-isometries, all meridians have the same length. Then by Lemma \ref{lem:syj}, $\ell_{\min}^{\rm sym}(S^2,g_\varepsilon, \iota)$ equals the length of a simply covered meridian.

Consider the meridian $\gamma(t)=(\cos t, 0, \sin t),$ $0\leq t \leq 2 \pi.$ Note that $\gamma(0) \in Q.$ We compute
\[
\ell_{\min}^{\rm sym}(S^2,g_\varepsilon, \iota) = \int_0^{2\pi}\lvert \dot{\gamma}(t)\rvert_{g_\varepsilon} dt  =\int_0^{2\pi}e^{\varepsilon z(\gamma(t))^2} \lvert \dot{\gamma}(t)\rvert_{g_0} dt 
=\int_0^{2\pi}e^{\varepsilon \sin^2t}   dt.
\]
Since $e^x > 1+x$ for $x>0,$ for every $\varepsilon>0$ we have
\[
\ell_{\min}^{\rm sym}(S^2,g_\varepsilon, \iota)  >  \int_0^{2\pi}(1+ \varepsilon \sin^2 t)     dt = 2 \pi \left(1 + \frac{\varepsilon}{2}\right),
\]
where the inequality is strict since $\sin^2 t>0$ except at finitely many points. By Lemma \ref{eq:Qstaillofepsilon}, $\ell_{\min}(S^2,g_\varepsilon) \leq \ell_{g_{\varepsilon}}(Q)=2\pi.$ Consequently, for every $\varepsilon>0,$ we have 
\begin{equation}\label{eq:nue}
\mathfrak{R}(S^2,g_\varepsilon,\iota) \geq \frac{\ell_{\min}^{\rm sym}(S^2,g_\varepsilon, \iota)}{2\pi} > 1+\frac{\varepsilon}{2} >1.
\end{equation}

 It remains to impose the pinching condition. 
 Since   $g_\varepsilon=e^{2\varepsilon z^2}g_0$ is conformal to $g_0,$ its Gaussian curvature is given by
\begin{equation}\label{eq:Kgepsilon}
K_{g_\varepsilon}= e^{-2\varepsilon z^2} ( K_{g_0} -  \varepsilon \Delta_{g_0}(z^2) )=  e^{-2\varepsilon z^2} ( 1 -  \varepsilon \Delta_{g_0}(z^2) ),
\end{equation}
where $\Delta_{g_0} = {\rm div}_{g_0}({\rm grad}_{g_0})$ denotes the Laplace-Beltrami operator of $g_0.$
See  \cite[Theorem 7.30]{Lee}. In spherical coordinates $(x,y,z)=(\sin \phi \cos \theta, \sin \phi \sin \theta, \cos \phi),$  with $0\leq \theta\leq2\pi$ and $0\leq \phi \leq \pi,$
 by setting $h(z)=z^2 = \cos^2 \phi,$ we compute
\begin{align*}
    \Delta_{g_0} h  = \frac{1}{\sin \phi} \partial_\phi (\sin \phi  \cdot \partial_\phi h) + \frac{1}{\sin^2 \phi} \partial^2_{\theta} h = 2 \sin^2 \phi - 4 \cos^2 \phi = 2-6z^2.
\end{align*}
This smoothly extends over the poles. 
Combining this with \eqref{eq:Kgepsilon}   gives
\[
K_{g_\varepsilon} =e^{-2\varepsilon z^2}( 1 - 2 \varepsilon + 6\varepsilon z^2).
\]
For $0<\varepsilon<\frac{1}{2},$ this curvature is positive. For $s=z^2 \in [0,1],$ we compute
\[
\frac{d}{ds}\left( e^{-2\varepsilon s}(1-2\varepsilon +6\varepsilon s)\right) = 4\varepsilon e^{-2\varepsilon s}(1+\varepsilon - 3\varepsilon  s) >0.
\]
It follows that the minimum is attained at $s=0,$ i.e.~on the equator, and the maximum at $s=1,$ i.e.~at the poles
\[
\min K_{g_{\varepsilon}}= 1 - 2\varepsilon, \qquad \max K_{g_{\varepsilon}} = e^{-2\varepsilon}(1+4\varepsilon).
\]
Fix $ \delta \in (0,1)$ and take $\varepsilon = (1-\delta)/4 \in (0,1/4).$ Since $e^{2 \varepsilon}>1+2\varepsilon,$ we have
\[
\frac{\min K_{g_\varepsilon}}{\max K_{g_\varepsilon}} =    \frac{e^{2\varepsilon}(1-2\varepsilon)}{ 1+4\varepsilon }>\frac{(1+2\varepsilon)(1-2\varepsilon)}{ 1+4\varepsilon } = 1 - 4\varepsilon +\frac{12 \varepsilon^2}{1+4\varepsilon}>1-4\varepsilon = \delta.
\]
Then by \eqref{eq:nue} we find
\[
\mathfrak{R}(S^2,g_\varepsilon,\iota)>1+\frac{\varepsilon}{2}=1+\frac{1-\delta}{8}.
\]

Define the  rescaled  metric 
\[
 \tilde{g}_\varepsilon   := (\max  K_{g_\varepsilon}) g_\varepsilon.
\]
Then $\iota$ is still an isometry of $(S^2, \tilde{g}_{\varepsilon}).$
Since 
\[
\ell_{\tilde{g}_{\varepsilon}}=\sqrt{\max K_{g_\varepsilon}} \ell_{g_\varepsilon}, \qquad  K_{\tilde{g}_\varepsilon} = \frac{1}{\max K_{g_\varepsilon}} K_{g_{\varepsilon}},
\]
we have
\[
\mathfrak{R}( S^2, \tilde{g}_\varepsilon, \iota)   =  \mathfrak{R}(S^2, g_\varepsilon, \iota) >1 + \frac{1-\delta}{8}.
\]
and 
\[
 \delta<   \frac{\min K_{g_\varepsilon}}{\max K_{g_\varepsilon}}=\min K_{\tilde{g}_\varepsilon} \leq K_{\tilde{g}_\varepsilon} \leq \max K_{\tilde{g}_{\varepsilon}}=1.
\]
This completes the proof.  \hfill $\square$

\begin{remark}
Under the double covering $S^3 \to U_{g_0}S^2,$ the orbits of the lifted $g_0$-geodesic flow are the fibers of the Hopf fibration. The map
\[
\mathcal{F}_\varepsilon \colon U_{g_0}S^2 \to U_{g_\varepsilon}S^2, \quad \mathcal{F}_{\varepsilon}(q,v)=(q, e^{-\varepsilon z(q)^2}v)
\]
satisfies $\mathcal{F}_\varepsilon ^* \alpha_{g_\varepsilon} = e^{\varepsilon z^2}{\alpha_{g_0}},$ where $\alpha_g$ denotes the standard Liouville form on the unit tangent bundle $U_gS^2$ with respect to $g.$ 
 Recall from Lemma \ref{eq:Qstaillofepsilon} that $\ell_{g_\varepsilon}(Q)=2\pi.$ Moreover, as $\varepsilon \to 0,$
\begin{align*}
    \ell_{\min}^{\rm sym}(S^2,g_\varepsilon,\iota) &=\int_0^{2\pi}e^{\varepsilon \sin^2 t }dt\\
    &= \int_0^{2\pi}\left( 1 + \varepsilon \sin^2 t + O(\varepsilon^2) \right) dt\\
    & = 2\pi +\pi\varepsilon + O(\varepsilon^2).
\end{align*}
Thus, near $g_0,$ i.e.~for $\varepsilon>0$ sufficiently small, the two oriented lifts of the equator $Q,$ which are exchanged by $\rho_\iota $ (see Remark \ref{rmk:intrp}) have smaller action than the symmetric meridians. This parallels the perturbative construction in \cite[Section 2.4]{KKK}, where a pair of non-symmetric periodic orbits exchanged by the involution has smaller action than the symmetric orbits.

\end{remark}

 \section{Pinching and positive curvature}\label{sec:last}

\subsection{An upper bound under pinching}

Let $g$ be a smooth metric of revolution about the $z$-axis on $S^2,$ invariant under the reflection $\iota(x,y,z)=(x,y,-z),$ used in the previous section.  Assume the pinching condition $\delta \leq K_g \leq 1$ for some $\delta \in (0,1].$ The proof of   Lemma \ref{lem:syj} shows that the symmetric closed geodesics are exactly the meridians and their iterates. 

 By   Klingenberg's result \cite[Theorem 1]{Kli}, we have
\[
\ell_{\min}(S^2,g) \geq 2  {\rm inj}(S^2, g) \geq 2\pi.
\] 
Let $\gamma$ be a meridian, regarded as a simple closed geodesic.  To bound its length, set $g_\delta = \delta g,$ so that
\[
K_{g_\delta}=\frac{K_g}{\delta} \geq 1, \qquad \ell_{g_\delta}(\gamma)=\sqrt{\delta}\ell_g(\gamma).
\]
Constant rescaling preserves geodesics, so $\gamma$ is  also a simple cloased $g_\delta$-geodesic. Then by \cite{Top} (see also \cite[Theorem 2.11]{AH98}), we have
\[
\sqrt{\delta}\ell_g(\gamma)=\ell_{g_\delta}(\gamma) \leq 2 \pi.
\]
 Consequently, $\ell_{\min}^{\rm sym}(S^2, g,\iota) \leq 2\pi/\sqrt{\delta},$ and hence
 \[
 1 \leq \mathfrak{R}(S^2, g, \iota) \leq \frac{2\pi/\sqrt{\delta}}{2\pi} = \delta^{-1/2}.
 \]
Thus, Theorem \ref{thm:main} tells us that the geodesic symmetric ratio can be greater than one even under arbitrarily strong curvature pinching. The above upper bound  shows that for metrics of revolution satisfying these curvature bounds, the ratio tends to one   as $\delta \to 1. $

It is natural to ask for the optial upper bound, as a function of $\delta,$ for the symmetric ratio among all $\iota$-invariant metrics on $S^2,$ satisfying $\delta \leq K_g \leq 1.$  If $\delta >1/4,$ then a result due to Harris and Paternain \cite[Corollary 6.1]{HP} shows that the geodesic flow lifts to a dynamically convex Reeb flow  on $S^3.$ Hence, this question is related to the question   raised in \cite[Section 1]{KKK} of whether dynamical convexity can replace geometric convexity in obtaining a uniform upper bound for the symmetric ratio.

\subsection{Positive curvature without uniform pinching}

For $c>1,$ consider the prolate spheroid
\[
E_c =\{(x,y,z) \in \R^3 \mid x^2 +y^2 +\frac{z^2}{c^2}=1\}.
\]
Using the  diffeomorphism 
\[
\Phi_c \colon S^2 \to E_c, \quad (x,y,z)\mapsto (x,y,cz),
\]
we define a metric on $S^2$ by
\[
g_c:=\Phi^*_c ( g_{\rm Euc}|_{E_c}),
\]
where $g_{\rm Euc}$ denotes the standard Euclidean metric on $\R^3.$ Note that the reflection $\iota(x,y,z)=(x,y,-z) $ is a $g_c$-isometry. 
Using the same spherical coordinates as in the previous section,  we have
\[
g_c = (\cos^2 \phi +c^2 \sin ^2 \phi )d\phi^2 +\sin^2 \phi d\theta^2,
\]
and hence its Gaussian curvature is
\[
K_{g_c}=\frac{c^2}{( \cos^2 \phi +c^2 \sin^2\phi)^2}>0.
\]
Since $\min K_{g_c}= c^{-2}$ and $ \max K_{g_c}= c^2,$ the curvature pinching ratio of these metrics satisfies
\[
\frac{\min K_{g_c}}{\max K_{g_c}}=\frac{1}{c^4} \to 0 \quad \text{ as } \;  c \to \infty.
\]

Arguing as in Lemma \ref{eq:Qstaillofepsilon}, we see that $Q=\{z=0\}$  is a non-symmetric closed $g_c$-geodesic with $\ell_{g_c}(Q)=2\pi.$ 
Also, arguing as in Lemma \ref{lem:syj}, the symmetric closed $g_c$-geodesics are precisely the meridians and their iterates. Moreover, all meridians have the same length by rotational symmetry.

For the meridian $\gamma(t)=(\cos t, 0, \sin t),$ $0 \leq t \leq 2\pi,$ we compute
\[
\ell_{\min}^{\rm sym}(S^2, g_c, \iota)=\int_0^{2\pi} \lvert \dot{\gamma}(t)\rvert_{g_c}dt = \int_0^{2\pi}\sqrt{\sin^2 t + c^2 \cos^2 t} dt>c\int_0^{2\pi}\lvert \cos t \rvert dt = 4c.
\]
It follows that
\[
\mathfrak{R}(S^2,g_c,\iota)\geq \frac{\ell_{\min}^{\rm sym}(S^2,g_c,\iota)}{2\pi}>\frac{2c}{\pi} \to \infty \quad \text{ as } \; c \to \infty.
\] 

For symmetric convex domains with smooth boundary in $\R^{2n},$ the symmetric ratio is bounded above by two, see \cite{KKK}. The above family $(S^2, g_c, \iota)$ shows that    positive Gaussian curvature alone gives no analogous uniform bound for the geodesic symmetric ratio.

\bibliographystyle{abbrv}
\bibliography{mybibfile}

\end{document}